\documentclass[a4paper, 11pt]{article}
\usepackage{amsmath}
\usepackage{amsfonts}
\usepackage{amssymb}
\usepackage[english]{babel}
\usepackage{graphicx}
\usepackage{amsthm}
\usepackage[title]{appendix}

\usepackage{longtable}
\usepackage{tabularx}
\usepackage{booktabs}
\allowdisplaybreaks
\newtheorem{thm}{Theorem}[section]
\newtheorem{lem}[thm]{Lemma}

\newtheorem{prop}[thm]{Proposition}
\newtheorem{cons}[thm]{Construction}
\newcommand{\TD}{\mathrm{TD}}
\newcommand{\RT}{\mathrm{RTD}}
\newcommand{\OA}{\mathrm{OA}}
\newcommand{\IT}{\mathrm{ITD}}
\newcommand{\IS}{\mathrm{ITD}^{*}}
\newcommand{\F}{\mathbb F}
\newcommand{\IP}{\mathrm{ITD}^{+}}
\newcommand{\A}{\mathcal A}
\newcommand{\G}{\mathcal G}
\newcommand{\M}{\mathcal M}

\def\whitebox{{\hbox{\hskip 1pt
 \vrule height 6pt depth 1.5pt
 \lower 1.5pt\vbox to 7.5pt{\hrule width
    3.2pt\vfill\hrule width 3.2pt}%
 \vrule height 6pt depth 1.5pt
 \hskip 1pt } }}
\def\qed{\ifhmode\allowbreak\else\nobreak\fi\hfill\quad\nobreak
     \whitebox\medbreak}
\newcommand{\caseof}[1]{\par\smallskip\noindent\textbf{Case #1.}}

\newcommand{\ignore}[1]{}
\usepackage[numbers,sort&compress]{natbib}
\begin{document}

\baselineskip 16pt

\title{A lower bound for the existence of $\OA(3,5,v)$}

\author
{
\footnotesize \ Jiwen Zhang and Haitao Cao\thanks{E-mail: caohaitao@njnu.edu.cn}\\
      \scriptsize     School of Mathematical Sciences, Ministry of Education Key Laboratory for NSLSCS,\\ \scriptsize Nanjing Normal University, Nanjing 210023, China.\\
}

\date{}
\maketitle
\begin{abstract}
   An orthogonal array (OA) of index unity, order $v$, degree $k$ and strength $t$, denoted by $\OA(t,k, v)$, is a $v^t \times k$ array over a set $V$ of $v\ge 2$ symbols such that, in any $t$ columns, each ordered $t$-tuple over $V$ occurs exactly once as a row. The existence of $\OA(3,5,v)$ remains a longstanding open problem, particularly for values of $v \equiv 2 \pmod 4$. In this paper, we introduce a new combinatorial structure called $\IP$ and use it to give a new recursive construction for $\OA(3,k,v)$. Thus we obtain a lower bound for the existence of $\OA(3,5,v)$.


\smallskip
\end{abstract}

\section{Introduction}
Orthogonal arrays constitute a fundamental object of study in combinatorial design theory, with wide-ranging applications in statistics, coding theory, computer science, and related
fields \cite{BJ1999,B2005,CJ2007,HS1999,S2004}. An orthogonal array (OA) of index unity, order $v$, degree $k$ and strength $t$, denoted by $\OA(t,k, v)$, is a $v^t \times k$ array over a set $V$ of $v\ge 2$ symbols such that, in any $t$ columns, each ordered $t$-tuple over $V$ occurs exactly once as a row.
The construction and classification of orthogonal arrays are central problems in design theory. For strength $t=2$, comprehensive existence tables are available for $v<10^4$ \cite{CJ2007}. For $t\ge3$, much less is known. Bush \cite{B1952,B19522} constructed orthogonal arrays of index unity over finite fields and generalized MacNeish's theorem \cite{M1922}.

In 2010, Ji and Yin \cite{JY2010} used difference matrices to prove that an $\OA(3,5,v)$ exists for every $v\ge4$ with $v\not\equiv2\pmod4$. Yin, Wang, Ji, and Li \cite{YW2011} subsequently constructed two infinite families of $\OA(3,5,v)$ with $v\equiv2\pmod4$. Li and Cao \cite{LC2024} introduced three-dimensional orthogonal complete large sets of disjoint incomplete Latin squares and used them to construct further infinite families of $\OA(3,5,4n+2)$.
For $k=6$, Ji and Yin \cite{JY2010} used difference matrices with adders to construct an $\OA(3,6,v)$ for $v=15$ and $21$. They also established existence for $v\ge5$ satisfying both $\gcd(v,4)\ne2$ and $\gcd(v,18)\ne3$. In 2020, Sun \cite{S2020} constructed an $\OA(3,6,33)$. More recently, Lu \cite{L2026} proved existence for every odd $v\ge5$. We summarize the main known results for $k=5$ and $6$ below. For further results, see \cite{LC2024,LC2026}.
Let $x$ range over positive integers and $g$ over positive integers congruent to $3$ modulo $4$ whose prime-power factors are all at least $7$. Define
\[
\M=\{v\ge 4:v\not\equiv 2\pmod 4\}\cup\{35xg+a:x\equiv a\pmod 4, a=5,7\}.
\]

\begin{thm}[\cite{JY2010,YW2011}]\label{oa35}
An $OA(3,5,v)$ exists for any $v \in \M$.
\end{thm}

\begin{thm}[\cite{LC2024}]
Let $g \equiv 1 \pmod 4$ be a positive integer whose prime-power factors are all $\ge 7$. Then there exists an $\OA(3,5,v)$ for all $v = 215g + 35,335g + 55,473g + 77$.
\end{thm}

\begin{thm}[\cite{JY2010,S2020,L2026}]
An $\OA(3,6,v)$ exists for any $v\ge 5, v\not\equiv 2\pmod 4$.
\end{thm}

\begin{thm}[\cite{LC2026}]
Let $q \ge 5$ be a prime power and let $g \equiv 3 \pmod 4$, $x$ be positive integers such that prime-power factors of $9x$, $qx$ and $g$ are all $\ge 7$. If $qx+1 \not\equiv2\pmod4$, then there exists an $\OA(3,6,9qxg+9)$.
\end{thm}

\begin{thm}[\cite{ZC2027}]
Let $g$ be a positive integer whose prime-power factors are all $\ge 8$. Then there exists an $\OA(3,7,v)$ for all $v=448g+56, 4\,823g+689, 7\,056g+72, 16\,400g+200$.
\end{thm}

We introduce a new concept called $\IP(t,k;v,f^d)$ and combine it with some previous known designs  to give a  new construction for  $\OA(3,k,v)$. Thus we obtain a lower bound for the existence of an $\OA(3,k,v)$ for $k=5,6,7$. Especially for $k=5$, we prove the following main result.

\begin{thm}\label{main}
An $\OA(3,5,v)$ exists for every integer
$v\ge 59\cdot(101)^2\cdot10^8+3.$
\end{thm}

\section{Preliminary}

A transversal design (TD) of order $v$, index unity and block size $k$, denoted by $\TD(t,k,v)$, is defined as a triple $(X,\mathcal{G}, \mathcal{A})$ where
(1) $X$ is a set of $kv$ elements (called points);
(2) $\G$ is a partition of $X$ into $k$ groups of size $v$;
(3) $\A$ is a set of $k$-subsets (called blocks) of $X$ each intersecting any group at exactly one point;
(4) any $t$-tuple of points from distinct groups occurs in exactly one block.
It is well known (see, for example, \cite{CJ2007}) that a $\TD(t,k,v)$ and an $\OA(t,k,v)$ are two equivalent combinatorial objects.
Specially, the existence of a $\TD(2,k,v)$, an $\OA(2,k,v)$ and a set of $k-2$ mutually orthogonal Latin squares(MOLSs) of side $v$ is all equivalent.

An incomplete transversal design $\IT(t,k;v,w)$ is a quadruple $(X,Y,\G,\A)$ satisfying the following properties:
(1) $X$ is a set of $kv$ elements (called points).
(2) $\G$ is a partition of $X$ into $k$ subsets (called groups) of cardinality $v$.
(3) $Y\subseteq X$ satisfying $|Y \cap G| = w$ for any group $G \in \G$.
(4) $\A$ is a set of $k$-subsets (called blocks) of $X$ each intersecting any group at exactly one point.
(5) Any $t$-set of points from distinct groups either occurs in $Y$ or in a unique block but not both (and hence $Y$ is a hole).
If property (5) in the definition of an $\IT(t,k;v,w)$ is replaced by (5*) Any $t$-set $T$ of points from distinct groups occurs in a unique block if $|T \cap Y | \le 1$ and no blocks otherwise, then the quadruple
$(X,Y,\G,\A)$ satisfying properties (1), (2), (3), (4), and (5*) is called an $\IS(t,k;v,w)$.

A parallel class is a set of blocks that partitions the point set.
An $\RT(2,k,d)$ is a $\TD(2,k,d)$ whose blocks can be partitioned into
$d$ parallel classes. Such a resolution is obtained from a $\TD(2,k+1,d)$
by deleting the last group and grouping the blocks by the deleted point.
For $d=1$ we use the one-block design.

\begin{thm}[\cite{CJ2007}]\label{rtd}
There exists an $\RT(2,5,d)$ for every odd integer $d$ except for $d=3$.
\end{thm}

\begin{lem}\label{poly}
Let $n\ge5$ and $\gcd(n,6)=1$. There exists an $\OA(3,5,n)$ whose
rows, viewed as blocks, can be partitioned into $n$ classes
$\A_1,\ldots,\A_n$, each forming an $\RT(2,5,n)$.
\end{lem}
\begin{proof}
Index the five groups by $t\in\{0,1,2,3,4\}$ and identify a row
$(z_t)_{t=0}^4$ with the block $\{(t,z_t):0\le t\le4\}$.
For $a,b,c\in\mathbb Z_n$, put
\[
 P_{a,b,c}(t)=at^2+bt+c,\qquad
 R(a,b,c)=\bigl(P_{a,b,c}(t)\bigr)_{t=0}^{4}.
\]
For distinct $i,j,\ell\in\{0,1,2,3,4\}$, the determinant of the
coefficient matrix of the three evaluations in $a,b,c$ is
$(i-j)(i-\ell)(j-\ell)$. Each difference has absolute value between
$1$ and $4$ and hence is a unit in $\mathbb Z_n$. Thus any three
entries in prescribed positions determine a unique $(a,b,c)$.
The $n^3$ rows form an $\OA(3,5,n)$.
Index the classes by $a\in\mathbb Z_n$ and set
\[
 \A_a=\{R(a,b,c):b,c\in\mathbb Z_n\},\qquad
 \mathcal P_{a,b}=\{R(a,b,c):c\in\mathbb Z_n\}.
\]
The uniqueness of $(a,b,c)$ shows that the $\A_a$ partition the rows.
For fixed $a$, two evaluations at distinct $i,j$ determine $b,c$
uniquely, since the determinant in these two variables is $i-j$.
Hence $\A_a$ forms a $\TD(2,5,n)$. For fixed $a,b$, each entry
$at^2+bt+c$ runs through $\mathbb Z_n$ exactly once as $c$ varies.
Thus each $\mathcal P_{a,b}$ is a parallel class, and the $n$ such
classes partition $\A_a$.
\end{proof}

\section{A new recursive construction for $\OA(3,k,v)$}

Throughout this section, $k\ge3$, $I_n=\{1,\ldots,n\}$ and
$I_0=\varnothing$. A triple consists of three points from distinct
groups. Points outside the hole are called ordinary points.
We first give an inflation lemma. The inner construction then uses
one parallel class from each of $d$ block-disjoint transversal designs
of strength two. The outer construction uses $d$ block-disjoint
parallel classes from a single transversal design of strength two.

\begin{lem}\label{inflate}
Suppose that a $\TD(3,k+1,s)$, a $\TD(3,k,q)$ and an $\IS(3,k;q+f,f)$
exist. Then an $\IS(3,k;qs+af,af)$ exists for every integer $0\le a\le s$.
\end{lem}
\begin{proof}
Let $G_1,\ldots,G_k,A$ be the groups of the given $\TD(3,k+1,s)$.
Delete $A$ from every block. The resulting blocks form a
$\TD(3,k,s)$ on $X=\bigcup_{i=1}^k G_i$, since every triple in $X$
determines a unique original block. In particular, distinct blocks
remain distinct after deletion. For $c\in A$, let $\mathcal D_c$
consist of the blocks obtained by deleting $c$ from the blocks
through $c$. These collections partition the new block set.
Each $\mathcal D_c$ forms a $\TD(2,k,s)$, since any two points of
$X$ from distinct groups determine a unique original block with $c$.
Choose distinct $c_j\in A$ for $j\in I_a$. Replace every $u\in X$
by a set $Q_u$ of $q$ ordinary points and introduce sets $H_{i,j}$
of $f$ hole points for $i\in I_k$ and $j\in I_a$. Take all these
sets to be pairwise disjoint. Put
\[
 G_i^*=\bigcup_{u\in G_i}Q_u\ \cup\ \bigcup_{j\in I_a}H_{i,j},
 \qquad Y_j=\bigcup_{i\in I_k}H_{i,j},\qquad Y=\bigcup_{j\in I_a}Y_j.
\]
Each $G_i^*$ has $qs+af$ points, including $af$ points of $Y$.
For a block $B$ of the $\TD(3,k,s)$, write $Q(B)=\bigcup_{u\in B}Q_u$.
If $B\in\mathcal D_{c_j}$ for some $j\in I_a$, place an
$\IS(3,k;q+f,f)$ on $Q(B)\cup Y_j$ with hole $Y_j$.
Otherwise place a $\TD(3,k,q)$ on $Q(B)$.
In each case the local groups are the intersections of the local
point set with the $G_i^*$.
Take the union of all local block sets. A triple of ordinary points
projects under $Q_u\mapsto u$ to a triple in $X$ and thus determines
a unique base block $B$. Its local design covers the triple once.
For a triple with one point in $Y_j$, the other two points project
to a pair that lies in exactly one block of $\mathcal D_{c_j}$.
Only the starred design on this block can cover the triple, and it
does so once. No local block contains two hole points. These are
exactly the conditions for an $\IS(3,k;qs+af,af)$, including the
case $a=0$.
\end{proof}

For the intermediate design, partition the $w=df$ hole points in
each group $G_i$ into sets $H_{i,1},\ldots,H_{i,d}$ of size $f$.
Put $Y_j=\bigcup_{i=1}^k H_{i,j}$ and $Y=\bigcup_{j=1}^d Y_j$.
We call the $Y_j$ subholes. Replace condition (5) in the definition
of an $\IT(t,k;v,w)$ by the following condition.

\noindent $(5^+)$ A $t$-set $T$ of points from distinct groups occurs
in exactly one block if $|T\cap Y|\le1$, or if $|T\cap Y|=2$ and
$|T\cap Y_j|=2$ for some $j$. It occurs in no block otherwise.

The resulting design is denoted by $\IP(t,k;v,f^d)$. We use this
definition only for $t=3$ in what follows.

\begin{lem}\label{inner}
Let $1\le d\le x$. Suppose that a $\TD(3,k,x)$ on $(X,\G)$ has a
block set partitioned as
$\A_1\mathbin{\dot\cup}\cdots\mathbin{\dot\cup}\A_d
\mathbin{\dot\cup}\mathcal B$, where each $(X,\G,\A_j)$ is a
$\TD(2,k,x)$ containing a parallel class $\mathcal P_j$.
Suppose further that the following designs exist:
\[
 \text{(1) }\TD(3,k,q),\qquad
 \text{(2) }\IS(3,k;q+f,f),\qquad
 \text{(3) }\IT(3,k;q+f,f).
\]
Then there exists an $\IP(3,k;qx+df,f^d)$.
\end{lem}
\begin{proof}
Write $\G=\{G_1,\ldots,G_k\}$. Replace each $u\in X$ by a set $Q_u$
of $q$ ordinary points and adjoin $d$ sets $H_{i,j}$ of $f$ hole
points to each enlarged group. All the sets $Q_u$ and $H_{i,j}$ are
pairwise disjoint. As in Lemma~\ref{inflate}, put
\[
 G_i^*=\bigcup_{u\in G_i}Q_u\ \cup\ \bigcup_{j=1}^d H_{i,j},
 \quad Q(B)=\bigcup_{u\in B}Q_u,\quad
 Y_j=\bigcup_{i=1}^kH_{i,j},\quad Y=\bigcup_{j=1}^dY_j.
\]
For each base block $B$, use the following local design, with groups
induced by the $G_i^*$. In the last two rows the hole is $Y_j$.
\[
\begin{array}{lll}
\hline
 \text{Base block}&\text{Point set}&\text{Local design}\\
\hline
 B\in\mathcal B & Q(B)&\TD(3,k,q)\\
 B\in\A_j\setminus\mathcal P_j & Q(B)\cup Y_j&\IS(3,k;q+f,f)\\
 B\in\mathcal P_j & Q(B)\cup Y_j&\IT(3,k;q+f,f)\\
\hline
\end{array}
\]
Let $\A^*$ be the union of the local block sets. No block contains
three hole points. We check the remaining triples $T$.

\caseof{1} $|T\cap Y|=2$. If the two hole points belong to different
subholes, no local point set contains both. If both belong to $Y_j$,
only the ordinary incomplete designs on blocks of $\mathcal P_j$
can cover $T$. Let the ordinary point lie in $Q_u$. Since
$\mathcal P_j$ partitions $X$, exactly one of its blocks contains
$u$. Its local design covers $T$ exactly once.

\caseof{2} $|T\cap Y|=1$. Let the hole point lie in $Y_j$ and let
the ordinary points project to $u,v$. The pair $\{u,v\}$ belongs to
a unique block of $\A_j$ because $(X,\G,\A_j)$ is a $\TD(2,k,x)$.
Both types of incomplete design cover such a triple once, so this
block gives the unique occurrence of $T$.

\caseof{3} $|T\cap Y|=0$. The three projections determine a unique
block of the base $\TD(3,k,x)$. Each of the three local designs
covers every triple of ordinary points on its point set exactly once.

Thus $(5^+)$ holds. The local block sets are disjoint, since a
repeated block would repeat a triple. Each $\A_j$ has $x^2$ blocks,
of which $x$ belong to $\mathcal P_j$, leaving $(x-d)x^2$ blocks in
$\mathcal B$. With $m=qx$ and $w=df$, we obtain
\[
\begin{aligned}
 |\A^*|&=(x-d)x^2q^3+dx(x-1)(q^3+3q^2f)
               +dx\bigl((q+f)^3-f^3\bigr)\\
       &=m^3+3m^2w+3mdf^2.
\end{aligned}
\]
Each group has $m+w$ points and meets each $Y_j$ in $f$ points,
as required.
\end{proof}

\begin{cons}\label{two}
Let $w=df$ and $1\le d\le g$. Suppose that
$(X,\G,\A\mathbin{\dot\cup}\mathcal B)$ is a $\TD(3,k,g)$
and that $(X,\G,\A)$ is a $\TD(2,k,g)$ containing $d$ pairwise
block-disjoint parallel classes $\mathcal Q_1,\ldots,\mathcal Q_d$.
Suppose further that the following designs exist:
\[
 \begin{array}{ll}
 \text{(1) }\TD(3,k,m),&\text{(2) }\IS(3,k;m+w,w),\\
 \text{(3) }\IP(3,k;m+w,f^d),&\text{(4) }\RT(2,k,d).
 \end{array}
\]
Then there exists an $\IT(3,k;mg+w,w)$. If a $\TD(3,k,w)$ also exists, then there exists a $\TD(3,k,mg+w)$.
\end{cons}
\begin{proof}
Write $\G=\{G_1,\ldots,G_k\}$. Let $U_1,\ldots,U_k$ be the groups
of the given $\RT(2,k,d)$ and let $\mathcal R_1,\ldots,\mathcal R_d$
be its parallel classes. Put $U=\bigcup_{i=1}^k U_i$ and take $U$
disjoint from $X$. Choose sets $L,F$ of sizes $m,f$, respectively.
Define
\[
 Y=U\times F,\qquad X^*=(X\times L)\cup Y,\qquad
 G_i^*=(G_i\times L)\cup(U_i\times F).
\]
Each $G_i^*$ has $mg+w$ points and contains $w=df$ hole points.
For each $j\in I_d$, the class $\mathcal R_j$ partitions $U$ into
$d$ blocks. Hence $\mathcal Y_j=\{C\times F:C\in\mathcal R_j\}$
partitions $Y$ into $d$ subholes, each meeting every $G_i^*$ in
$f$ points. Assign this partition to the entire class $\mathcal Q_j$.
Put $\mathcal Q=\bigcup_{j=1}^d\mathcal Q_j$. For each base block
$B$, place the following local design on the indicated point set,
using the groups induced by the $G_i^*$.
\[
\begin{array}{lll}
\hline
 \text{Base block}&\text{Point set}&\text{Local design}\\
\hline
 B\in\mathcal B & B\times L&\TD(3,k,m)\\
 B\in\A\setminus\mathcal Q &(B\times L)\cup Y&\IS(3,k;m+w,w)\\
 B\in\mathcal Q_j &(B\times L)\cup Y&\IP(3,k;m+w,f^d)\\
\hline
\end{array}
\]
Both incomplete designs have hole $Y$. In the last row, relabel
the hole points within each group so that the subholes are exactly
the members of $\mathcal Y_j$. This is possible because every
subhole has $f$ points in each group. The disjointness of the
$\mathcal Q_j$ makes the assignment unambiguous.
Let $\A^*$ be the union of all local block sets. No block contains
three points of $Y$. We verify that every other triple $T$ occurs once.

\caseof{1} $|T\cap Y|=2$. Write the hole points as $(u,\alpha)$ and
$(v,\beta)$ and the ordinary point as $(z,\gamma)$. The points $u,v$
lie in different groups of the $\RT(2,k,d)$, so exactly one block $C$
contains both. Let $\mathcal R_j$ be the unique class containing $C$.
Thus $j$ is the unique index for which the two hole points lie in
the same member of $\mathcal Y_j$. By $(5^+)$, only the designs on
blocks of $\mathcal Q_j$ can cover $T$. Since $\mathcal Q_j$
partitions $X$, exactly one such block contains $z$. Its intermediate
design covers $T$ once.

\caseof{2} $|T\cap Y|=1$. Only blocks in $\A$ receive a design
using $Y$. The projections of the two ordinary points lie together
in exactly one block of the $\TD(2,k,g)$ on $\A$. The local design
on this block covers $T$ once, whether it is starred or intermediate.

\caseof{3} $|T\cap Y|=0$. The three projections determine exactly
one block of the base $\TD(3,k,g)$. Its local design covers $T$ once.

The three cases establish the required coverage and show that the
local block sets are pairwise disjoint. Since $|\A|=g^2$ and
$|\mathcal Q|=gd$, the number of blocks is
\[
\begin{aligned}
 |\A^*|&=(g-1)g^2m^3+g(g-d)(m^3+3m^2w)\\
       &\quad+gd(m^3+3m^2w+3mdf^2)\\
       &=(mg+w)^3-w^3.
\end{aligned}
\]
This gives the asserted $\IT(3,k;mg+w,w)$. If a $\TD(3,k,w)$
exists, place it on $Y$ with groups $U_i\times F$. Its blocks cover
precisely the previously uncovered triples, each once. Adjoining
them gives a $\TD(3,k,mg+w)$.
\end{proof}

\section{Lower Bound for the Existence of $\OA(3,5,v)$}
We use a single pair of incomplete designs, each with one hole point per group. We then use number-theoretic arguments to derive the explicit bound.

\begin{lem}\label{seed}
There exists an $\IS(3,5;60,1)$.
\end{lem}
\begin{proof}
Index the columns by $\mathbb Z_5$. Work over $\F_{59}$ and let $c=25,~ X=(1,0,-1,-c,c),~Z=(0,1,c,-c,-1),~P=\langle X,Z\rangle$.
Write $v_i=(X_i,Z_i)^{\mathsf T}$. The identity $c^2+c=1$ gives $v_{i+2}=cv_{i+1}-v_i$,
$\det(v_i,v_{i+1})=1$ and $\det(v_i,v_{i+2})=c$.
Thus any two columns are independent. The space $P$ consists of all
cyclic sequences satisfying this recurrence, so it is invariant under
the cyclic left shift $\sigma$. Let
\[
\begin{aligned}
 H&=(\infty,36,0,0,23),&R_1&=(0,0,6,51,22),\\
 R_2&=(0,0,5,31,34),&R_3&=(0,0,11,6,42).
\end{aligned}
\]
Take all five shifts of $H$, all shifts of $\pm R_j$ for $1\le j\le3$,
and the constant rows $(t,t,t,t,t)$ for
\[
 t\in C=\{0,\pm2,\pm3,\pm5,\pm6,\pm7,\pm9,\pm13,\pm15,
             \pm16,\pm18,\pm20,\pm23,\pm25\}.
\]
Add every vector in $P$ to each of these $62$ rows, leaving
$\infty$ fixed. A triple with a specified hole point determines one
shift of $H$ and then a unique vector of $P$ by independence of the
other two columns. No row contains two hole points.
For ordinary triples, cyclic symmetry reduces the check to columns
$(0,1,2)$ and $(0,1,3)$. The corresponding linear forms are
\[
 L_1(u)=\frac{u_0-cu_1+u_2}{2-c},\qquad
 L_2(u)=\frac{cu_0+cu_1+u_3}{2c+1}.
\]
Each form vanishes on the projection of $P$, which has dimension two
and hence equals its kernel. Each ordinary projected row therefore
generates exactly the triples with its value of the form, each once.
The two shifts of $H$ that are ordinary on each projection give
$\pm1$ for $L_1$ and $\pm10$ for $L_2$, respectively. Write $|z|_{59}$
for the least absolute residue in magnitude. Substituting
$36^{-1}=41$ and $51^{-1}=22$ gives the following values in order
$i=0,1,2,3,4$.
\begin{center}
\begin{tabular}{ccc}\hline
 & $|L_1(\sigma^iR_j)|_{59}$ & $|L_2(\sigma^iR_j)|_{59}$\\\hline
$R_1$ & $10,12,26,14,17$ & $1,8,21,29,19$\\
$R_2$ & $28,19,27,8,22$ & $26,17,24,4,11$\\
$R_3$ & $21,4,24,29,11$ & $14,12,28,27,22$\\\hline
\end{tabular}
\end{center}
Including both signs and the contributions from $H$ gives every
element of $\F_{59}\setminus C$ once in each projection.
Both forms take the value $t$ on the constant row with entry $t$.
This supplies the remaining values exactly once and proves the
existence of the required $\IS(3,5;60,1)$.
\end{proof}

\begin{thm}\label{family}
If $x,g\ge5$, $\gcd(xg,6)=1$, $5\le d\le x\le g$ and
$d$ is odd, then there exists an array $\OA(3,5,59xg+d)$.
\end{thm}
\begin{proof}
Set $q=59$, $f=1$, $m=59x$ and $w=d$. Theorem~\ref{oa35}
gives both a $\TD(3,5,59)$ and a $\TD(3,5,60)$. In the latter,
choose a block, designate its five points as the hole and delete
the block. Every triple contained in the hole was covered by this
block alone, and all other triples retain their unique blocks.
This gives an $\IT(3,5;60,1)$. Lemma~\ref{seed} with $f=1$ gives
the matching $\IS(3,5;60,1)$.

Apply Lemma~\ref{poly} with $n=x$. From the partition of the
$\TD(3,5,x)$ choose $d$ of its $x$ resolvable $\TD(2,5,x)$ designs
and one parallel class in each. Put all remaining blocks in
$\mathcal B$. Lemma~\ref{inner} now yields an $\IP(3,5;m+w,1^d)$.

The same partition also supplies the hypothesis of
Lemma~\ref{inflate}. Adjoin a sixth group $\{c_1,\ldots,c_x\}$ and
extend every block in $\A_i$ by $c_i$. A triple in the first five
groups retains its unique block, and a triple containing $c_i$ is
covered exactly once because the other two points determine a
unique block in $\A_i$. This gives a $\TD(3,6,x)$. Applying
Lemma~\ref{inflate} with $s=x$ and $a=d$ gives an $\IS(3,5;m+w,w)$.
The direct product of the $\TD(3,5,x)$ and the $\TD(3,5,59)$
gives a $\TD(3,5,m)$.

Finally, apply Lemma~\ref{poly} with $n=g$. Choose one of the
block sets forming an $\RT(2,5,g)$ as $\A$ and take $d$ of its $g$
parallel classes. This is possible since $d\le x\le g$.
As $d$ is odd and $d\ge5$, Theorems~\ref{rtd} and~\ref{oa35}
give an $\RT(2,5,d)$ and a $\TD(3,5,d)$, respectively.
Construction~\ref{two} therefore gives a $\TD(3,5,mg+w)$, equivalently
an $\OA(3,5,59xg+d)$.
\end{proof}

To apply Theorem~\ref{family} to an even order $v$, we need
$5\le v-59xg\le x$. We choose two integers on opposite sides of
a common centre $n$ so that their product is $n^2-h^2$.
The following lemma gives the required control of the remainder.

\begin{lem}\label{arith}
Let $q$ be a positive odd integer and let $d_0$ be a positive integer.
Suppose that $Y>0$ satisfies
\[
 Y>d_0+6+36q+(12q+1)\sqrt{2Y}.
\]
Then every even integer $v\ge qY^2+d_0$ admits a representation $v=qxg+d,~\gcd(xg,6)=1,~d_0\le d\le x\le g$,
where $x,g,d$ are positive integers and $d$ is odd.
\end{lem}
\begin{proof}
Put
\[
 T=\frac{v-d_0}{q},\qquad n=\lceil\sqrt T\rceil,\qquad
 t=\sqrt{n^2-T}.
\]
Since $T\ge Y^2$, we have $n\ge Y$. The inequalities
$(n-1)^2<T\le n^2$ give
\[
 0\le t^2=n^2-T<2n-1<2n.
\]
Let $x=n-h$ and $g=n+h$. To ensure $\gcd(xg,6)=1$, it
suffices to take $h$ of parity opposite to $n$ and to avoid
$h\equiv n,-n\pmod3$. In particular, we could choose
\[
 h\equiv
 \begin{cases}
  1\pmod3,&3\mid n,\\
  0\pmod3,&3\nmid n.
 \end{cases}
\]
Together with the parity condition this specifies one residue class
modulo $6$. Take the least integer $h\ge t$ in that class. Then
$0\le h-t<6$.
Set $x=n-h$, $g=n+h$ and $d=v-qxg$. The choice of $h$ gives
$x\le g$ and $\gcd(xg,6)=1$. Since $q,x,g$ are odd and $v$ is even,
$d$ is odd. Moreover, $xg=n^2-h^2$ and $T=n^2-t^2$, so
\[
 d=d_0+q(h-t)(h+t)\ge d_0.
\]
Using $h<t+6$ and $t<\sqrt{2n}$, we obtain
\[
 d<d_0+12q\sqrt{2n}+36q,\qquad
 x>n-\sqrt{2n}-6.
\]
To compare these bounds, divide the hypothesis on $Y$ by $Y$.
Since $n\ge Y>0$,
\[
 \frac{d_0+6+36q}{n}+(12q+1)\sqrt{\frac2n}
 \le \frac{d_0+6+36q}{Y}+(12q+1)\sqrt{\frac2Y}<1.
\]
Thus $d_0+12q\sqrt{2n}+36q<n-\sqrt{2n}-6$, proving
$0<d_0\le d<x\le g$.
\end{proof}

\begin{proof}[Proof of Theorem~\ref{main}]
Take $q=59$, $d_0=5$ and $Y=1\,010\,000$. Since
$2Y=2\,020\,000<(2843/2)^2$, we have
\[
 d_0+6+36q+(12q+1)\sqrt{2Y}
 <2135+709\cdot\frac{2843}{2}
 =1\,009\,978.5<Y.
\]
Write $N=59Y^2=59\cdot101^2\cdot10^8$ and let $v\ge N+3$.
If $v\not\equiv2\pmod4$, Theorem~\ref{oa35} applies directly.
Otherwise, since $N\equiv0\pmod4$, the smallest possible $v$
is $N+6$. In particular, $v\ge 59Y^2+5$, so Lemma~\ref{arith}
gives $v=59xg+d$ with $\gcd(xg,6)=1$, $d$ odd and
$5\le d\le x\le g$. Theorem~\ref{family} now gives the required
$\OA(3,5,v)$.
\end{proof}

\section{Conclusion}

Assigning a partition of the hole to each selected parallel class
allows the intermediate designs to cover every triple containing
exactly two hole points once. For $k=5$, Theorem~\ref{main} gives an explicit lower bound. We also obtain $\IS(3,5,59+f,f)$ where $f=7,12,13,28,29$. By allowing more choices of the inner design and checking the remaining orders $v\equiv2\pmod4$, we obtain the smaller bound $160\,677\,359$. Appendix~\ref{app:five} gives the proof and describes the computation.
For $k=6$ and $7$, the same recursive construction uses matching
ordinary and starred incomplete designs with hole size $13$ and
$q=2\,279$ and $93\,227$ (see \cite{ZC2027}), respectively. A finite check of residue classes gives the corresponding computer-assisted bounds.

\begin{thm}\label{higher}
For $k\in\{6,7\}$, an $\OA(3,k,v)$ exists for every integer $v\ge v_k$,
where either entry in row $k$ of Table~\ref{tab:bounds} may be used
as $v_k$.
\end{thm}

\begin{table}[htbp]
\vspace{-1em}
\centering
\caption{Sufficient thresholds for the existence of $\OA(3,k,v)$.}
\label{tab:bounds}
\renewcommand{\arraystretch}{1.17}
\begin{tabular}{@{}ccc@{}}
\toprule
$k$ & Theoretical bound & Computer-assisted bound\\
\midrule
$5$ & $59\cdot101^2\cdot10^8+3$ & $160\,677\,359$\\
$6$ & $5^2\cdot43\cdot53\cdot10^{22}+91$
    & $2^2\cdot43\cdot53\cdot281^2\cdot10^{16}+91$\\
$7$ & $5^6\cdot53\cdot1759\cdot10^{28}+91$
    & $2^4\cdot3^4\cdot53\cdot1759\cdot10^{26}+91$\\
\bottomrule
\end{tabular}
\end{table}

\noindent{\bf Acknowledgments:} This work was supported by the National Natural Science Foundation of China
under Grant No. 12471313 (Haitao Cao).

\noindent{\bf AI use declaration}
The computer searches for examples of $\IS$ and the proofs for computer-assisted bound were assisted by AI. The
authors take full responsibility for the content of the paper.

\clearpage
\appendix
\section{The computer-assisted bound for five columns}\label{app:five}

\begin{prop}\label{prop:assisted}
An $\OA(3,5,v)$ exists for every integer $v\ge160\,677\,359$.
\end{prop}

By Theorems~\ref{oa35} and~\ref{main}, it suffices to cover the set
\[
 \mathcal V=\{v\equiv2\pmod4:
 160\,677\,362\le v\le60\,185\,900\,000\,002\}.
\]
We give two extensions of Theorem~\ref{family} and then verify that
the resulting families cover $\mathcal V$. We check the small input designs directly. For each target order it
then suffices to certify a choice of parameters, without constructing
the array of that order.

\subsection{Splitting the parallel classes}
Let $E=\{n\ge5:n$ is odd and $(3\nmid n$ or $9\mid n)\}$, $S=\{1,13,28,29\}$.
For every $n\in E$, the conclusion of Lemma~\ref{poly} holds.
Indeed, each prime power in the factorization of $n$ is at least
$5$. Over the field of each such order use the same quadratic
polynomials at five distinct field elements. The proof of
Lemma~\ref{poly} applies since all differences are nonzero.
Take the direct product, indexing each block class by the tuple of
leading coefficients and each parallel class within it by the tuple
of linear coefficients.
For the inner order $x$ we need only a $\TD(3,5,x)$ whose blocks
partition into $x$ copies of a $\TD(2,5,x)$ on the same groups,
each containing at least one parallel class. Call this condition
$(*)$. For $s\ge0$, let $C(s)$ be the minimum number of summands
from $S$, with repetitions allowed, whose sum is $s$. Thus
\[
 C(0)=0,\qquad C(s)=1+\min_{\substack{b\in S\\b\le s}}C(s-b)
 \quad(s\ge1).
\]

\begin{lem}\label{app:batch}
Suppose $x$ satisfies $(*)$, $g\in E$, and $1\le d\le g$ is odd
with $d\ne3$. Put
\[
 a=\min\{d,\lfloor g/d\rfloor\},\qquad
 p=\lceil d/a\rceil.
\]
If $p+C(d-p)\le x$, then an $\OA(3,5,59xg+d)$ exists.
\end{lem}

\begin{proof}
Use the outer construction of Construction~\ref{two} with $m=59x$ and
$w=d$. Identify the $d$ hole points in each group with the points
of the corresponding group of an $\RT(2,5,d)$, which exists by
Theorem~\ref{rtd}. Split each of its $d$ parallel classes into $a$
batches of sizes differing by at most one. Assign the $ad$ batches
to distinct parallel classes of one resolvable $\TD(2,5,g)$ in
the outer design. This is possible since $ad\le g$.
Consider a batch of $r\le p$ blocks. They are disjoint and each
selects one hole point in each group. Keep these $r$ sets of five
points as subholes. Write $d-r=b_1+\cdots+b_\ell$ with
$b_i\in S$ and $\ell=C(d-r)$. In each group partition the remaining
hole points into sets of these sizes, matching sets of the same
index across the groups. Since $1\in S$, $r+C(d-r)\le r+(p-r)+C(d-p)\le x$.
We can therefore assign the $r+\ell$ subholes to distinct block
classes of the inner design in $(*)$.

For each of the first $r$ classes use the two incomplete designs
with parameters $(3,5;60,1)$ as in Lemma~\ref{inner}, using the
ordinary design on one parallel class and the starred design
elsewhere. For each of the other $\ell$ classes use only
$\IS(3,5;59+b_i,b_i)$ from Lemma~\ref{seed}. On all unused classes
use $\TD(3,5,59)$. The triple check in Lemma~\ref{inner} still
applies. Each ordinary triple occurs once, and a single hole point
selects the unique class in which the other two projections determine
a block. A triple with two hole points occurs once precisely when
the two lie in a common block of the batch. Only the first $r$
classes can cover such triples.

Use this inner design on each block of the assigned outer parallel
class. Replacing every ordinary incomplete design in one such inner
construction by its starred counterpart gives the
$\IS(3,5;59x+d,d)$ needed on the other blocks of the selected
$\TD(2,5,g)$. Outside that design use the product
$\TD(3,5,59x)$. Each pair of hole points in distinct groups belongs
to exactly one block of the $\RT(2,5,d)$ and hence to exactly one
batch. The ordinary point selects a unique block of the assigned
outer parallel class. The other triples are covered as in
Construction~\ref{two}. Filling the hole with a $\TD(3,5,d)$ completes
the construction, using the one-block design for $d=1$ and
Theorem~\ref{oa35} otherwise.
\end{proof}

For example, $161\,110\,982=59\cdot13\cdot210\,053+331$.
Here $a=331$ and $p=1$. The decomposition
$330=9\cdot29+2\cdot28+13$ leaves room for the single selected
block, since $1+9+2+1=13$.

\subsection{Additional inner orders}
The following lemma supplies inner orders outside $E$. A weight
counts the number of times a block is used in a covering of the
points of a derived design.

\begin{lem}\label{app:weights}
Let a $\TD(3,6,n)$ have a distinguished group $A$. For every $c\in A$,
suppose that the blocks through $c$ admit nonnegative integer weights
$w_B$ such that
\[
 \sum_{B\supseteq\{c,z\}}w_B=m
 \qquad\text{for every point }z\text{ outside }A.
\]
If $m\ge5$ and $\gcd(m,6)=1$, then $x=nm$ satisfies $(*)$.
\end{lem}

\begin{proof}
Replace each point by $m$ copies indexed by $\mathbb Z_m$.
For each pair $c,z$ in the hypothesis, partition $0,\ldots,m-1$
into consecutive intervals of lengths $w_B$ indexed by the blocks
through $c,z$. Let $\ell(B,z)$ be the sum of the preceding lengths.
This notation is unambiguous since $B$ determines $c$.
Write $B=\{c,z_0,\ldots,z_4\}$, with the $z_i$ in a fixed group order.
On the copies of its points use the rows
\[
 \left(u,\bigl(ui^2+bi+e+\ell(B,z_i)\bigr)_{i=0}^4\right),
 \qquad u,b,e\in\mathbb Z_m.
\]
Any three evaluation columns determine $u,b,e$ by the determinant
in Lemma~\ref{poly}. The first column and two evaluations determine
them by the invertibility of the difference of the evaluation points.
Thus each local array has strength three. Every triple projects to a
unique base block, giving a $\TD(3,6,nm)$.
Fix a copy $(c,u)$. In each block through $c$ take $b=0$ and
$0\le e<w_B$ and delete the first coordinate. For each $z_i$, the
chosen indices are the intervals assigned to $z_i$, all translated
by the same $ui^2$. They cover its $m$ copies exactly once. Thus each derived
design has a parallel class. Deleting the distinguished group gives
$(*)$ as in Lemma~\ref{inflate}.
\end{proof}

\paragraph{Finite certificates.}
For $n=15,21$ we use the arrays of Lu~\cite[Construction~3.4]{L2026}.
The supplementary file \texttt{weights.py} lists the $n$ quadruples
$(X_i,Y_i,Z_i,T_i)$, indexed from $0$, defining the rows
\[
 (a-X_i,a+X_i,b+Y_i,b-Y_i,T_i-a-b+Z_i,T_i-a-b-Z_i)
 \quad(a,b\in\mathbb Z_n).
\]
The first coordinate indexes $A$. For a fixed value $c$ set
$a=c+X_i$. The entry at position $ni+b$ (starting at zero) in
\texttt{weights}$n$\texttt{\_}$m$\texttt{.txt} gives the weight of
this block, using the same list for every $c$. The verifier checks
all $\binom63=20$ three-column projections of each array and, for
every $c$, checks the $5n$ weight sums in Lemma~\ref{app:weights}.
Table~\ref{tab:cert} lists the five certificates used below. Here
$m$ is the replication factor of Lemma~\ref{app:weights}.

\begin{table}[htbp]
\centering
\caption{Additional inner orders and the number of orders they cover
in the last step of the verification.}\label{tab:cert}
\begin{tabular}{@{}rrrrr@{}}
\toprule
$n$ & $m$ & $x=nm$ & $g$ & Orders covered\\
\midrule
15&299&4\,485&617&8\\
15&77&1\,155&2\,389&14\\
15&235&3\,525&805&10\\
21&59&1\,239&2\,359&11\\
15&41&615&7\,117&16\\
\bottomrule
\end{tabular}
\end{table}

\subsection{Verification of the finite range}
\begin{proof}[Proof of Proposition~\ref{prop:assisted}]
For $x,g\in E$ with $x\le g$, write $z=59xg$.
Since $C(s)\le s$, Lemma~\ref{app:batch} covers all members of
$\mathcal V$ in
\begin{equation}\label{eq:basiccover}
 \{z+1\}\ \cup\ [z+5,z+x].
\end{equation}
Indeed, $z$ is odd, so every target in this set has odd remainder
$d=v-z$ with $d=1$ or $5\le d\le x$.

\paragraph{Upper range.}
For $v\in\mathcal V$ with $v\ge2\,871\,636\,850$, the program
\texttt{upper.cpp} uses only~\eqref{eq:basiccover}. It divides the
range into intervals $59n^2\le v<59(n+1)^2$ and stores the uncovered
targets in each interval as progressions of difference $4$.
For each centre $c$ from $n$ to $500n$, it takes
\[
 x=c-h,\qquad g=c+h,\qquad z=59(c^2-h^2),
\]
retaining $0\le h\le c-5$ with $x,g\in E$. The residue test for
$h$ has period $18$. For an uncovered progression with endpoints
$L,R$, it skips $h$ with $z+1>R$ and stops as soon as $z+x<L$,
since both endpoints decrease with $h$. The initial square-root
estimate for $h$ is corrected by integer comparisons.
The program removes only the intersection with~\eqref{eq:basiccover}
and stops processing an interval once it is empty. The finite limit
on $c$ suffices because the final list is empty in every interval.
This covers all $15\,045\,757\,090\,789$ targets in the upper range.

\paragraph{Lower range.}
For $160\,677\,362\le v\le2\,871\,636\,846$ with $v\equiv2\pmod4$,
\texttt{lower.cpp} stores one bit per target. It first marks
\eqref{eq:basiccover} for each $x,g\in E$ with $x\le g$ and
$59xg<2\,871\,636\,846$. For an unmarked target $v$ it then tries
the following tests in order, stopping at the first success.

\begin{enumerate}
\item For each $x\in E$ with $59x^2<v$, take the largest odd
$g\le(v-1)/(59x)$. Require $g\in E$, $g\ge x$ and apply
Lemma~\ref{app:batch} with $d=v-59xg$. It suffices to try this one
$g$ for each $x$. Indeed, $d\le29x$ because the $x$ available
classes accommodate at most $29$ points each, whereas reducing
$g$ by two increases $d$ by $118x$. The program also uses
$d^2\le xg$, which follows from $d\le ap$, $p\le x$ and $ad\le g$.
Thus $d<7\,000$ throughout this range.
\item For each factorization $v/2=rs$ with $5\le r\le s$, apply
the preceding test to $2r$ and $2s$ until one succeeds. Since $r,s$
are odd, Theorem~\ref{oa35} supplies the array of the complementary
order. The direct product gives an array of order $v$.
\item For each pair $(x,g)$ in Table~\ref{tab:cert}, apply
Lemma~\ref{app:batch} with $d=v-59xg$. Here $x$ need not be at most
$g$. Lemma~\ref{app:weights} supplies $(*)$.
\end{enumerate}

For clarity, the numerical test in steps 1 and 3 can be reproduced
by the following pseudocode. The values of $C$ are computed once
in increasing order from $0$ to $7\,000$.
\begin{quote}\small
\begin{tabbing}
\qquad\=\qquad\=\kill
$\operatorname{Test}(v,x,g)$\\
\> $d\gets v-59xg$\\
\> \textbf{if} $d<1$ or $d>g$ or $d=3$ or $d$ is even \textbf{then return} false\\
\> \textbf{if} $d^2>xg$ \textbf{then return} false\\
\> $a\gets\min\{d,\lfloor g/d\rfloor\}$, \quad $p\gets\lceil d/a\rceil$\\
\> \textbf{return} $p+C(d-p)\le x$
\end{tabbing}
\end{quote}
The following counts record each target only at its first successful
test.
\[
\begin{array}{lr}
\toprule
\text{Test}&\text{Newly covered orders}\\
\midrule
\text{Intervals in \eqref{eq:basiccover}}&676\,865\,684\\
\text{Splitting parallel classes with }x,g\in E&873\,973\\
\text{Direct products}&156\\
\text{Additional inner orders in Table~\ref{tab:cert}}&59\\
\midrule
\text{Total}&677\,739\,872\\
\bottomrule
\end{array}
\]
This equals $(2\,871\,636\,846-160\,677\,362)/4+1$. The two
ranges are consecutive in the residue class $2$ modulo $4$, so
they exhaust $\mathcal V$. Theorems~\ref{oa35} and~\ref{main} cover all remaining orders.
\end{proof}

\paragraph{Reproducibility.}
The supplementary archive contains the five weight lists and the
verification programs. Run \texttt{weights.py} under Python~3 with
assertions enabled. Compile \texttt{upper.cpp} and \texttt{lower.cpp}
as C++14 programs with assertions enabled and run each without
arguments. Both report zero uncovered orders. The archive also
includes independent projection checks for the starred designs
used in the computation.
\end{document}